\documentclass[11pt]{article}

\usepackage[margin=1.15in]{geometry}
\usepackage{amsmath,amssymb,amsthm,mathtools}
\usepackage{enumitem}
\usepackage[hidelinks]{hyperref}
\usepackage{microtype}

\newtheorem{theorem}{Theorem}[section]
\newtheorem{lemma}[theorem]{Lemma}
\newtheorem{proposition}[theorem]{Proposition}

\theoremstyle{remark}
\newtheorem{remark}[theorem]{Remark}

\newcommand{\lk}{\operatorname{Lk}}
\newcommand{\ord}{\operatorname{ord}}

\title{Face Colorings of $2$-Polyhedra}
\author{Vladimir Turaev}
\date{}

\begin{document}
\maketitle

\begin{abstract}
Let $T$ be a triangulation of a finite $2$-polyhedron~$P$.
A pure face coloring of $T$ is an assignment of elements of a given set of colors to the faces (i.e., $2$-simplices) of $T$ such that any two faces of~$T$ sharing a vertex or an edge have different colors. The smallest number of colors in a pure face coloring of~$T$ is denoted $\xi(T)$ and is called the pure
chromatic number of~$T$.  We estimate $\xi (T)$ from above using  simple numerical characteristics of $T$ and~$P$. We  show that the numerical characteristics of $P$ appearing in our estimates can be arbitrarily large, even for simply connected \(2\)-polyhedra.
\end{abstract}

\section{Introduction}

 A \emph{face coloring} of a simplicial complex~$T$ is an assignment of elements of a fixed set, called the \emph{set of colors}, to the faces (i.e., the $2$-simplices) of~$T$. A face coloring of~$T$ is \emph{pure} if any two faces of~$T$ sharing a vertex or an edge have different colors. The smallest number of colors in a pure face coloring of~$T$ is denoted $\xi(T)$ and is called the \emph{pure
chromatic number} of~$T$. We put $\xi(T)=0$ if $T$ has no faces.
This number was first introduced by B.~Chen and S.~Lawrencenko \cite{ChenLawrencenko1999} for triangulations of surfaces, under the name of the cyclic chromatic number. They conjectured that for every triangulation $T$ of a  closed surface $P$ the number $\xi(T)$ is bounded from above by the sum of the number of vertices of $T$ and a simple numerical characteristic of~$P$. This conjecture was recently proved by
J.M.~Campbell \cite{Campbell2026}.

We establish here a similar bound for any triangulation~$T$ of an arbitrary finite 2-polyhedron~$P$.    Denote the set of vertices of~$T$ by $V(T)$.  The number of elements of a finite set $V$ is denoted~$|V|$. 

\begin{theorem}\label{thm:number}
For every finite $2$-polyhedron $P$ there is an integer $C$ such that every triangulation $T$ of $P$ satisfies $ \xi(T)\leq |V(T)|+C$.
\end{theorem}

We emphasize that the integer $C$  does not depend on~$T$.
The smallest nonnegative integer $C=C(P)$ satisfying the conditions of the theorem is a topological invariant of the polyhedron~$P$.

The proof of Theorem~\ref{thm:number} is based on the following coloring method: we order the vertices of $T$ in a certain specific way, then we color all faces containing the first vertex, then we color all yet uncolored faces containing the second vertex, then we do the same for the third vertex, etc.
A different  coloring method yields  a different upper bound for $\xi(T)$. 
 Define the \emph{face degree} $d(v)$ of a vertex $v \in V(T)$ to be the number of faces containing $v$. Put
 \begin{equation}\label{eq:intro}
  \Delta(T)=\max_{v\in V(T)}d(v),
\end{equation}
with $\Delta(T)=0$ if $T$ has no faces. Since the faces incident to any given vertex  must have different colors, we necessarily have $\Delta(T)\leq\xi(T)$. Our second result shows how closely this  bound approximates the pure chromatic number.

\begin{theorem}\label{thm:main}
For every finite $2$-polyhedron $P$ there is a nonnegative integer $K$ such that every triangulation $T$ of $P$ satisfies
$
 \xi(T)\leq\Delta(T)+K$.
\end{theorem}

As above, the integer $K$  does not depend on~$T$.
The smallest integer $K=K(P)$ satisfying the conditions of the theorem is  a topological invariant of~$P$.

For triangulations of closed surfaces, the problem of obtaining an estimate as in Theorem~\ref{thm:main} was explicitly raised by Chen and Lawrencenko [3, p. 95].

We will prove the two theorems above and discuss other aspects of the theory of face colorings. In particular, we will offer several estimates from above for the numbers $C(P)$ and $ K(P)$.

\medskip

\noindent\textit{Notation.} The sets of vertices, edges, and faces of a triangulated space~$T$ are denoted by $V(T)$, $E(T)$, and $F(T)$, respectively. Similarly, the sets of vertices and edges of a graph $\Gamma$ are denoted by $V(\Gamma)$ and $E(\Gamma)$, respectively. The Euler characteristic of $\Gamma$ is given by
$\chi(\Gamma)=|V(\Gamma)| - |E(\Gamma)|$.

\medskip
\noindent\textit{Statement.}
This paper was written with the assistance of OpenAI's ChatGPT. The author is fully responsible for its mathematical content.

\section{The singular graph}

Throughout the paper, $P$
is a  finite $2$-polyhedron. For any point $x\in P$, its link $\lk_P(x)$ in~$P$ is a finite graph (possibly empty). A small neighborhood of~$x$ in~$P$ is a cone over $\lk_P(x)$. We call a point $x\in P$ \emph{flat} if $\lk_P(x)= S^1$.
A point of~$P$ is flat if and only if it has a neighborhood homeomorphic to an open disk.
The set of flat points of~$P$ is open in~$P$.

Let $
 \Gamma=\Gamma(P)\subset P$ be the set of non-flat points of~$P$.
 We call $\Gamma$ the \emph{singular graph} of~$P$.
Clearly, $\Gamma$ is a  finite topological graph,  possibly with isolated points and circle components. Some edges of~$\Gamma$ may be loops, and $\Gamma$ may have different edges with the same endpoints.

We can describe flat points  of $P $ in terms of any  triangulation $T$ of $P$.
  For each edge $e$ of~$T$,   define its \emph{order}
$
 \ord_T(e)$ to be the number of faces of~$T$ containing $e$. Then
 a point of $P$ is flat if and only if it lies in the interior of a face of $T$, or lies in the interior of an edge of $T$ of order~2, or is a vertex of $T$ whose simplicial link is a circle.

\begin{lemma}\label{lem:Gamma}
For every triangulation $T$ of $P$, the edges of $T$ of order  $\neq 2$, together with their endpoints  and the isolated points of the singular graph $\Gamma=\Gamma(P)$, form a triangulation $\Gamma_T$ of this graph.
Also,
\begin{equation}\label{eq:est1}
 |E(\Gamma_T)| \le |V(T)| - \chi(\Gamma).
\end{equation}
\end{lemma}

\begin{proof}
Let $e$ be an edge of $T$.  A link in~$P$ of any interior point of~$e$ consists of two vertices, corresponding to the two directions along $e$, joined by $\ord_T(e)$ arcs, one for each  face of~$T$ containing $e$.  This link is a circle if and only if $\ord_T(e)=2$.  Thus the  part of $\Gamma$ formed by the non-isolated points is precisely the union of the edges of $T$ of  order $\neq 2$.
  This implies the first assertion.
To prove the second assertion, observe that
\[
 |E(\Gamma_T)|=|V(\Gamma_T)|-\chi(\Gamma_T)
 = |V(\Gamma_T)|- \chi(\Gamma).
\]
Clearly, an isolated point of $\Gamma$ cannot lie in the interior of a face or  an edge of~$T$.  Thus, all isolated points of $\Gamma$ are vertices of $T$.
Therefore all vertices of $\Gamma_T$ are vertices of $T$, and so
$|V(\Gamma_T)|
 \le |V(T)|$.  This implies Formula \eqref{eq:est1}.
\end{proof}

\section{The numbers $Q, A$ and the first estimates}\label{sec:face-count}

Given a triangulation $T$ of $P$ we define the number
\begin{equation}\label{eq:orderQ}
 Q=\max\bigl(\{2\}\cup\{\ord_T(e):e\in E(T)\}\bigr) \geq 2.
\end{equation}
This number depends only on $P$ and is a topological invariant of $P$. Indeed, let $T'$ be another triangulation of $P$. Pick an edge of $T$ of order $m\geq3$. Choose a point $x$ in the interior of this edge which is not a vertex of $T'$.
A small cone neighborhood of $x$ is contractible and the complement of the cone point in this neighborhood retracts onto the link $\lk_P(x)$  of~$x$. By excision and the exact sequence of the pair,
\[
 H_2(P,P\setminus\{x\};\mathbb R)\cong H_1(\lk_P(x);\mathbb R)\cong {\mathbb R}^{m-1}.
\]
In $T'$ the point $x$ cannot lie inside a face, since then the link would be a circle and the rank of its $H_1$ would be one. Therefore $x$ is an interior point of an edge. If the order of this edge  is $m' \geq 3$ then $H_1(\lk_P(x) ; \mathbb R)={\mathbb R}^{m'-1}$. For  edges of order $m'= 0, 1, 2$,  the corresponding   homology vector space has dimension $0,0,1$, respectively.
 Hence in all cases $m'=m$. Reversing the roles of $T$ and $T'$ proves that the same orders occur in both triangulations. Hence, both lead to the same  number~$Q$. We write $Q=Q(P)$. 

Another useful  invariant of $P$ is the number
\[
 A=A(P)=-2\chi(P)-(Q-2)\chi(\Gamma(P)).
\]
We use $A$ in the next lemma.

\begin{lemma}\label{lem:vertexdegree+}
If $T$ has $n=|V(T)|$ vertices and $f=|F(T)|$ faces, then
\begin{equation}\label{eq:Fexact}
 f=2n-2\chi(P)+\sum_{e\in E(\Gamma_T)}(\ord_T(e)-2).
\end{equation}
As a consequence,
\begin{equation}\label{eq:facebound}
 f\leq Qn+A.
\end{equation}
\end{lemma}

\begin{proof}
 Each face of $T$ contributes 3 to the sum of the edge orders. Hence
\[
 \sum_{e\in E(T)}\ord_T(e)=3f.
\] Adding the obvious equality $2n -2\chi(P) -2|E(T)|=-2f$  we get $$2n-2\chi(P)+\sum_{e\in E(T)}(\ord_T(e)-2)=f.$$ The edges of order 2 contribute zero to the sum. By Lemma~\ref{lem:Gamma} the remaining edges are precisely those of $\Gamma_T$. This proves \eqref{eq:Fexact}.

Since each summand in the sum on the right-hand side of \eqref{eq:Fexact} is at most $Q-2\geq0$, we deduce from \eqref{eq:est1}, \eqref{eq:Fexact} that
\[
 f\leq 2n-2\chi(P)+(Q-2)(n-\chi(\Gamma)).
\]
Collecting the terms in $n$ yields \eqref{eq:facebound}.
\end{proof}

\begin{theorem}\label{thm:3f} 
\[
 \sum_{v\in V(T)}d(v)=3f\leq3(Qn+A).
\]
\end{theorem}

The equality here is obtained by counting pairs consisting of a face of $T$ and one of its vertices. The inequality directly follows from \eqref{eq:facebound}.

\section{Two proofs of Theorem~\ref{thm:number}}\label{sec:vertices}

In this section we give two proofs of Theorem~\ref{thm:number} based on the same techniques but leading to different constants. 
Throughout the section we fix a triangulation $T$ of~$P$. Set $n=|V(T)|$ and $f=|F(T)|$. If $f=0$, then $\xi(T)=0$ and all our claims are immediate. We therefore assume that $f>0$. Also, the vertices of $T$ with zero face degree play no role in  the computation of $\xi(T)$ and in the coloring procedure. 

\subsection*{A bound on face degrees}

Set
\[
 c(P)=\max\bigl(\{0\}\cup\{-\chi(\lk_P(x))\}_{x\in P}\bigr)\geq 0.
\]
Since  the link of a point has the same topological type at all points in the interior of a simplex of~$T$, only finitely many integers occur on the right-hand side.
Moreover, the number $c(P)$ is a topological invariant of~$P$. Indeed,  take a cone neighborhood of a point $x\in P$. The cone is contractible and the punctured cone deformation retracts onto $\lk_P(x)$. The Euler characteristic of the pair (the cone, the punctured cone) is therefore equal to $1-\chi(\lk_P(x))$. By excision, this gives
\[
 1-\chi(\lk_P(x))=\sum_{j=0}^{2}(-1)^j
 \dim_{\mathbb R}H_j(P,P\setminus\{x\};\mathbb R).
\]
The right-hand side depends only on the pair $(P,x)$ and so the number $\chi(\lk_P(x))$ depends only on this pair. 

We can use $c=c(P)$ to bound  the face degrees of the vertices of $T$. Namely, pick
 a vertex $v$ of~$T$ and put $L=\lk_T(v)$. Each neighbor of $v$ gives rise to a vertex of~$L$, and each face containing $v$ gives rise to an edge of $L$, namely the edge of this face opposite~$v$. Hence $|V(L)|\leq n-1$ and $|E(L)|=d(v)$. By the definition of the Euler characteristic,
\begin{equation}\label{eq:link}
 d(v)=|V(L)|-\chi(L)\leq n-1+c.
\end{equation}
Taking the maximum over all vertices gives
\begin{equation}\label{eq:maximumlink}
 \Delta(T)\leq n-1+c(P).
\end{equation}

\subsection*{Ordering the vertices of~$T$}

List the vertices $v_1,\ldots,v_n$ of~$T$ so that their face degrees $d_i=d(v_i)$ satisfy $d_1\geq d_2\geq \cdots\geq d_n$.

\begin{lemma}\label{lem:degrees}
The triangulation $T$ has a pure face coloring using at most
\begin{equation}\label{eq:sumdegrees072} M=
 \max_{i}\min\{3d_i-2,\ d_i+2Q(i-1)\} \end{equation}
colors where $Q=Q(P)$. (If $F(T)=\varnothing$, we set $M=0$.)
\end{lemma}

\begin{proof} We color $T$ by processing the vertices in the order $v_1,\ldots,v_n$. At the $i$-th step, we
color, in any order, all still uncolored faces containing $v_i$.
Suppose that we are about to color a face $\sigma$ with vertices
$v_i,a,b$. Then  both $a$ and $b$ have to occur after $v_i$ in our list
as otherwise $\sigma$ would already be colored. Thus,
$1 \le d(a),d(b)\le d_i$.
Let $k$ be the number of already colored faces meeting
$\sigma$. Counting these faces through their  vertices (one of those must be $v_i$ or $a$,   or $b$) gives
\[
 k\le (d_i-1)+(d(a)-1)+(d(b)-1)\leq 3d_i-3.
\]
We also estimate $k$ in a different way.  At most $d_i-1$ of the $k$ already colored faces meeting~$\sigma$ contain $v_i$. Every other one
contains $a$ or $b$ and was colored at an earlier step  $j=1,2,...,i-1$. For each such~$j$, at most~$Q$ faces contain both $v_j$ and~$a$
since all these faces contain the edge $v_ja$ (and there are no such faces if this edge does not exist in~$T$). A similar estimate
holds with~$a$ replaced by~$b$. Hence $k\leq d_i-1+2Q(i-1)$. Therefore we can color $\sigma$ if our palette has  $\geq 3d_i-2$ or $\geq d_i+2Q(i-1)$ colors.
Thus, the palette of~$M$ colors  suffices at every step. This proves the lemma.
\end{proof}

\subsection*{First proof of Theorem~\ref{thm:number}}

\begin{lemma}\label{lem:linear} 
Put
\[B=
 B(P)=\max\{c+18Q^2-4Q-1,\ \lfloor A/Q\rfloor-2\}.
\]
Then
\[
 \xi(T)\leq n+B=|V(T)|+B.\]
\end{lemma}

\begin{proof} 
For $i=1,...,n$, set
\[
  m_i=\min\{3d_i-2,d_i+2Q(i-1)\}.
\] We claim that  $m_i\leq n+B$ for all $i$. Then taking the maximum over all $i$ and applying Lemma~\ref{lem:degrees} we obtain the result.

 To prove our claim recall  that $d_1\geq d_2\geq ... \geq d_n$ and that by \eqref{eq:link} we have $d_i\leq n-1+c$ for all $i$. 
 Also, for all $i$, 
\begin{equation}\label{eq:two}
 i\cdot d_i\leq\sum_{j=1}^i d_j\leq\sum_{j=1}^n d_j=3f.
\end{equation} Now we separate two cases. If $i< 9Q$, then
\[
 m_i\leq d_i+2Q(i-1)\leq n-1+c+2Q(9Q-2) \leq n+B.
\]
If $i\geq 9Q$, then using the inequality $f\leq Qn+A$, we obtain 
\[
 3d_i\leq\frac{9f}{i}\leq\frac fQ\leq n+\frac AQ.
\] Therefore  \[
 m_i\leq 3d_i-2\leq n+\lfloor A/Q\rfloor-2\leq n+B.
\]
 In both cases $m_i\leq n+B$. \end{proof}

Since $B$ depends only on $P$, Lemma~\ref{lem:linear} directly  implies Theorem~\ref{thm:number}.

\subsection*{Second proof of Theorem~\ref{thm:number}}

\begin{lemma}\label{lem:vertices} Put $A_+=\max\{A,0\}$ where $A=A(P)$ and $$B'=B'(P)= c+\max\left\{12Q^2,\,
 3Q^2+\left\lfloor\sqrt{9Q^4+12QA_+}\right\rfloor\right\}.$$
 Then
\[
 \xi(T)\leq n+B' =|V(T)|+B'.\]
\end{lemma}

\begin{proof}
Pick any $i=1,...,n$ and define $m_i$ as in the proof of Lemma~\ref{lem:linear}. We estimate the excess
\[
 x_i=m_i-n-c.
\]
 The inequality $m_i\leq3d_i-2$  in the definition of $m_i$  (together with $d_i\leq n-1+c$) implies that
\begin{equation}\label{eq:basic}
 x_i\leq 3d_i - 2-n-c=2d_i -2 +d_i-n-c\leq 2d_i-3.
\end{equation}
In particular, if  $d_i<6Q^2$, then  $x_i<12Q^2$.

Suppose that $d_i\geq6Q^2$. We claim that then $x_i\leq3Q^2+\sqrt{9Q^4+12QA_+}$.  Indeed, the inequality $m_i\leq d_i+2Q(i-1)$ in the definition of $m_i$ implies that $$ x_i\leq d_i+2Qi-2Q -n-c.$$ Substituting here   $i\leq3(Qn+A)/{d_i}$ (Formulas \eqref{eq:two} and $f\leq Qn+A$) we get   \begin{equation}\label{eq:excess}
 x_i\leq d_i-2Q-c+\left(\frac{6Q^2}{d_i}-1\right)n+\frac{6QA}{d_i}.
\end{equation}
As $d_i\geq6Q^2$,  the coefficient of $n$ in \eqref{eq:excess} is nonpositive. Since $n\geq d_i-c$ (Formula \eqref{eq:link}), replacing $n$ by $d_i-c$ can only increase the right hand side of \eqref{eq:excess}.  Doing it  and simplifying gives
\[
 x_i\leq 6Q^2-2Q+\frac{6Q(A-Qc)}{d_i}
 < 6Q^2+\frac{12QA_+}{2d_i}.
\]
Assume that $x_i>0 $, as otherwise our claim is obvious. By \eqref{eq:basic}, $2d_i>x_i$. Consequently,
\[
 x_i< 6Q^2+\frac{12QA_+}{x_i}.
\]
Multiplying by $x_i$ and completing the square yields
\[
 (x_i-3Q^2)^2<9Q^4+12QA_+.
\]
This implies our claim. We conclude that for all $i$,
$$m_i \leq n+c+\max\left\{12Q^2,\,
 3Q^2+\left\lfloor\sqrt{9Q^4+12QA_+}\right\rfloor\right\}.$$
 Taking the maximum over all $i$ and using Lemma~\ref{lem:degrees} we obtain the claim of the lemma.
\end{proof}

Since $B'$ depends only on $P$, Lemma~\ref{lem:vertices} directly implies Theorem~\ref{thm:number}.

\begin{remark}\label{rem:mall} Recall that $C(P)$ is the least nonnegative integer $C$ such that $\xi(T)\leq |V(T)|+C$ for every triangulation $T$ of $P$.
 Lemmas~\ref{lem:linear} and~\ref{lem:vertices} imply that 
$
 C(P)\leq \min\left\{B(P), \, B'(P)\right\} $.

If $P$ is a compact surface, possibly with boundary, then 
each edge of $T$ has order 1 or 2 and the link of each point of $P$
is a circle or an interval. Hence $Q=2$ and $c=0$.
Putting $s=-\chi(P)$ and $s_+=\max\{0,s\}$, we obtain $A=2s$ and
\[
 B(P)=\max\{63,s-2\},\qquad
 B'(P)=\max\left\{48,\,12+\left\lfloor\sqrt{144+48s_+}\right\rfloor\right\}.
\]
\end{remark}

\section{Proof of Theorem~\ref{thm:main}}\label{sec:maximum}

\subsection*{A property of simple graphs on surfaces}

\begin{lemma}\label{lem:simple}
A simple graph with $u$ vertices  and $e$ edges drawn on a compact  connected surface~$S$, possibly with boundary, satisfies
\begin{equation}\label{eq:surfacegraph}
 e\leq 3u+3\max\{0,-\chi(S)\}.
\end{equation}
\end{lemma}

\begin{proof}
Cap each boundary circle of~$S$ by a disk. This increases $\chi(S)$, does not increase $\max\{0,-\chi(S)\}$ and keeps the graph unchanged. It therefore suffices to prove \eqref{eq:surfacegraph}   when $\partial S=\emptyset$. 
Consider first the case where the graph has vertices of degree $0, 1$, or $2$. Deleting such a vertex together  with  incident edges we obtain a simple graph on $S$ with one fewer vertex. If we restore the deleted part, the right hand side of \eqref{eq:surfacegraph} increases by 3 while the left hand side increases by at most 2. Therefore proceeding by induction we can reduce ourselves to the case where the graph is empty (and the claim of the lemma is obvious) or all vertices of the graph  have degree $\geq 3$.  Assume now that the latter condition holds.

Take a small closed regular neighborhood $U$ of our graph in $S$. It deformation retracts onto the graph and has the same Euler characteristic $u-e$. The closures of the complementary regions are compact surfaces with boundary. Gluing them back to $U$ along circle components of $\partial U$  adds their Euler characteristics. Among these closures, only disks make a positive contribution to the sum, equal to 1 each. Every disk boundary follows at least three edge sides. Indeed, length 1 boundary would require a loop edge, and length 2 would require parallel edges or an immediate return along the same edge at a vertex of degree one. So, the lengths 1 and 2 are excluded by our assumptions. Each edge supplies at most two sides to the boundaries of the disks, so there are at most $2e/3$ disks. It follows that
\[
 \chi(S)\leq u-e+2e/3=u-e/3 
\] so that $e\leq 3u-3\chi(S)$.
This implies \eqref{eq:surfacegraph}.
\end{proof}

\subsection*{The numbers $L$ and $R $}

We define two numerical invariants $L=L(P)$ and $ R=R(P)$ of~$P$. By a {\emph {flat part}} of a subset of $ P$ we mean the set of all flat points of $P$ belonging to this subset.  For a point $x \in P$, let $l(x)$ be the number of connected components of the flat part of a sufficiently small punctured cone neighborhood of $x$.  Equivalently, $l(x)$ is the number of connected components of the 1-manifold obtained from the graph $\lk_P(x)$ by deleting all vertices of order $\neq 2$. It is clear that  $l(x)$ depends only on the pair $(P, x)$. Set $$L=L(P)=\max_{x\in P}l(x) \quad {\rm {and}} \quad R=R(P)=\sum_U\max\{0,-\chi(U)\},$$
where $U$ runs over the connected components of the flat part of~$P$. These components are open surfaces of finite topological type and  have finite Euler characteristics. Both $L$ and $R$ are topological invariants of $P$.

\begin{lemma}\label{lem:density-}
Let $H$ be a set of $h> 0$ vertices of a triangulation $T$ of $P$. Let $e$ be the number of edges of~$T$ of positive order with both endpoints in $H$. Then 
$
 e\leq 3Lh+3R.
$
\end{lemma}

\begin{proof}  The idea is to cut $P$ along its singular graph and to apply  Lemma~\ref{lem:simple} on the components of the resulting surface. We first use $T$ to construct
a certain  surface $S_T$.
Begin by taking a separate copy of each triangle (= face) of~$T$. Whenever two triangles
have a common edge of order~$2$, identify the corresponding sides
of their copies as in~$T$. Make no other identifications.
For instance, if three triangles have a common edge of order~$3$,
the three copies of this edge remain distinct.
Edges of order~$0$ are not used in the construction of $S_T$.
Denote the resulting space by $S_T$ and denote the natural projection $S_T\to P$
by~$\pi$.

Consider the corners of the triangles at a vertex~$v$ of~$T$.
Two such corners give the same point of $S_T$ if and only if
it is possible to relate the corresponding triangles  by a sequence of
triangles at~$v$, crossing each time an edge of order~$2$ adjacent to~$v$.
The same rule groups the edges of $\lk_P(v)$ into arcs and circles. 
Consequently,
$
 |\pi^{-1}(v)|=l(v)$. The union of the (non-punctured) corners in each of these classes is  a disk or a half-disk neighborhood of a point of $\pi^{-1} (v)$. Therefore near all points of $\pi^{-1} (V(T))$ the space $S_T$ is a surface, possibly with boundary.  Away from the corners the same  is clear from the construction. Thus, $S_T$ is a surface, possibly with boundary.

Recall that $\Gamma=\Gamma(P)$ is the singular graph of~$P$.
The restriction of $\pi$ to $S_T
\setminus \pi^{-1}(\Gamma)$ is a
homeomorphism onto $P\setminus\Gamma$. To see this, note that
each flat point of $P$ has a unique preimage and $\pi$ is a local
homeomorphism there. Indeed, the construction preserves a
neighborhood of every interior point of a triangle, of every
interior point of an edge of order~$2$, and of every vertex
whose link is a circle.

It is also clear that $\pi(\partial S_T)\subset \Gamma$. An interior
point of $S_T$ may also be carried to $\Gamma$, but only at a vertex.
For example, if $P$ and $T$ are obtained by gluing two closed triangulated surfaces  at 
a vertex, then cutting them apart gives two interior points over
this singular vertex.

It follows that for each connected component $S$ of $S_T$,
the set $S\setminus \pi^{-1}(\Gamma)$ is the interior of~$S$
with a finite number, say $k_S$, of points deleted. This set is
connected and $\pi$ maps it homeomorphically
onto a connected component $U$ of the flat part of~$P$. Clearly, $\chi(U)=\chi(S)-k_S\leq \chi(S)$. Moreover, 
each connected component
 $U$  of the flat part of~$P$
  is obtained in this way exactly once so that
                                                                                                                                                                                                                                                                                                                                                                                              \[
 \sum_S\max\{0,-\chi(S)\}
 \leq \sum_U\max\{0,-\chi(U)\}=R.
\]

 We  now prove the inequality $e\leq 3 Lh+3 R$.
Each of the $e$ edges in the statement of the lemma has a positive order and therefore belongs to at least one triangle.
Choose one such triangle for each edge and take the copy of
the edge in that triangle in $S_T$. The graph formed by these edges in $S_T$ is 
simple. Indeed, a loop (= edge with equal endpoints) would project to a loop in the 1-skeleton of~$T$, and 
distinct  edges with the same endpoints would project
to  distinct edges in the 1-skeleton of~$T$ with the same endpoints. Both are impossible since $T$ is a triangulation of~$P$.
Let $u_S$ and $e_S$ be the numbers of vertices and edges of
the part of this graph lying in a component~$S$ of $S_T$. All these vertices lie over~$H$. Hence
\[
 \sum_S u_S\leq\sum_{v\in H}l(v)\leq Lh.
\]
Applying Lemma~\ref{lem:simple} on each component $S$ of $S_T$ and summing up over all $S$, we obtain
\[
 e=\sum_S e_S\leq 3\sum_S u_S+
 3\sum_S\max\{0,-\chi(S)\}\leq 3Lh+3R.
\]
\end{proof}

\begin{lemma}\label{lem:density}
Under the assumptions of Lemma~\ref{lem:density-}, $e\leq bh$ with 
\begin{equation}\label{eq:densityconstant}
 b=b(P)=\max\left\{1,\frac{6L-1+\sqrt{(6L+1)^2+24R}}4\right\} \geq 1.
\end{equation}
\end{lemma}

\begin{proof}
Set $a=e/h$. Clearly, $e\leq h(h-1)/2$ and $a\leq (h-1)/2$. Equivalently, $h\geq 2a+1$. By Lemma~\ref{lem:density-}, 
\[
 a\leq \frac{3Lh+3R}{h}= 3L+\frac{3R}{h}
\leq 3L+\frac{3R}{2a+1}.
\]
Multiplying by $8(2a+1)$ and completing the square gives the equivalent inequality
\[
 (4a-6L+1)^2\leq (6L+1)^2+24R.
\]
Therefore $$a\leq (6L-1+\sqrt{(6L+1)^2+24R})/4\leq b$$ and $e=ah\leq bh$,
as claimed.
\end{proof}

\begin{theorem}\label{thm:degree} Put $t=\lfloor 2Qb\rfloor\geq 4$ with $Q=Q(P)$ as in \eqref{eq:orderQ} and $b=b(P)$  as in \eqref{eq:densityconstant}.
Then for any triangulation $T$ of $P$,
\[
 \xi(T)\leq\Delta(T)+2t-2,
\] where $  \Delta(T)=\max_{v\in V(T)}d(v)$.
\end{theorem}

\begin{proof}
Consider any nonempty family $\mathcal F$ of faces of $T$. Call a vertex of $T$ {\it large} if it belongs to more than $t$ members of $\mathcal F$. Denote the set of large vertices of $T$ by $H$ and put $h=|H|$. We claim that there is a member of $\mathcal F$ containing at most one large vertex. Suppose to the contrary that every member of $\mathcal F$ has at least two large vertices. Then $h\geq 2$ and every face in $\mathcal F$ has either one side with large endpoints or has three such sides.  Let $e$ be the number of edges which lie in the members of $\mathcal F$ and have two large endpoints. A face in $\mathcal F$ with two large vertices contains one such edge, and a face in $\mathcal F$ with three large vertices contains three such edges. Thus
\[
 (t+1)h\leq\sum_{\sigma\in\mathcal F}|\sigma\cap H|
 \leq 2\sum_{\sigma\in\mathcal F}\binom{|\sigma\cap H|}{2}
 \leq 2Qe\leq 2Qbh,
\]
where we identify a face with its set of vertices. The first inequality holds because each vertex in $H$ belongs to at least $t+1$ members of $\mathcal F$. The second inequality is obvious as $k\leq 2\binom{k}{2}$ for $k=2,3$. The sum of the binomial coefficients counts incidences of our $e$ edges with members of $\mathcal F$. Each such edge belongs to at most $Q$ faces, which gives the third inequality. The last inequality follows from Lemma~\ref{lem:density}, since all the $e$ edges have positive order and both endpoints in $H$. This contradicts the choice of $t$, since $t+1>2Qb$ and $h>0$.

Let $\sigma$ be a face containing at most one large vertex. Choose a vertex $v$ of $\sigma$ to be its large vertex if there is one, and an arbitrary vertex otherwise. At most $d(v)-1\leq \Delta(T)-1$ other faces of $\mathcal F$ contain this vertex. At each of the other two vertices of $\sigma$ there are at most $t-1$ other faces of $\mathcal F$. Adding these three bounds may count a face twice, but gives an upper bound of $\Delta(T)+2t-3$ for the number of other faces meeting $\sigma$.

Now we color the faces of~$T$ as follows. Start with the family of all faces of $T$ and remove a face containing at most one large vertex.  Do the same for the remaining family and the corresponding notion of large vertices. Continue until no faces remain. Color the faces of $T$ in the reverse order of removal beginning with the very last face. When a face is colored, the faces already colored are exactly those still present just after its removal. It is clear from the arguments in the previous paragraph that a palette of $\Delta(T)+2t-2$ colors  suffices to produce a pure face coloring at every step. This proves Theorem~\ref{thm:degree}. \end{proof}

Since $Q$ and $b$ in Theorem~\ref{thm:degree} depend only on $P$, this theorem directly implies Theorem~\ref{thm:main}.

\begin{remark}\label{rem:mall1} 
Consider  the smallest integer $K(P)\geq 0$ allowed in Theorem~\ref{thm:main}. 
By  Theorem~\ref{thm:degree},  $K(P)\leq 2t-2$ where $t=\lfloor 2Qb\rfloor$. 
For every triangulation $T$ of $P$ we have
\[
 \xi(T)\leq\Delta(T)+K(P)\leq |V(T)| -1+c(P)+K(P)
\]
where we use the inequality  $\Delta(T)\leq |V(T)| -1+c(P)$ which follows from \eqref{eq:maximumlink}.
This gives another proof of Theorem~\ref{thm:number}. 
 The least nonnegative integer $C(P)$ allowed in Theorem~\ref{thm:number} therefore satisfies
\[
 C(P)\leq\max\{0,c(P)+K(P)-1\} \leq c(P)+2t-3.
\]
In particular, if $P$ is a closed surface then $c(P)=0$ and we get $C(P)\leq\max\{0,K(P)-1\}$.
\end{remark}

\begin{remark}\label{rem:mall2} 
Suppose that $P$ is a compact connected surface, possibly with boundary.
The flat part of $P$ is its interior and has the same Euler characteristic
as $P$. Thus $L=1$ and $R=\max\{0,-\chi(P)\}$. By
\eqref{eq:densityconstant}, $b=(5+\sqrt{49+24R})/4$. Since $Q=2$,
Theorem~\ref{thm:degree} gives
\[
 K(P)\leq 2\left\lfloor 5+\sqrt{49+24R}\right\rfloor-2.
\]
In particular, if $P$ is the disk or the 2-sphere, then $R=0$ and  $K(P)\leq 22$.
\end{remark}

\begin{remark}\label{rem:sphere}
Campbell~\cite{Campbell2026} pointed out a substantially sharper
bound  for triangulations of the 2-sphere. Namely, it
follows from the results of Enomoto and Hor\v{n}\'ak~\cite{EnomotoHornak2009}
that for any triangulation~$T$ of the sphere,
$\xi(T)\le |V(T)|+4$ and $\xi(T) \le \Delta (T)+5$. Consequently, $C(S^2)\leq 4$ and $K(S^2)  \leq 5$.
\end{remark}

\section{Further examples}

It follows  from the definition of the numbers $C(P)$ and $K(P)$ that each triangulation $T$ of the 2-polyhedron $P$ yields lower bounds on these numbers:
\[
 C(P)\geq \xi(T)-|V(T)| \qquad {\rm  {and}} \qquad K(P)\geq \xi(T)-\Delta(T).
\]
We give here several examples illustrating these  bounds. In all our examples any two faces of the triangulation $T$ meet, so that $\xi(T)=|F(T)|$.

\medskip
\noindent\textit{The sphere.}
Let $T$ be the boundary of a triangular bipyramid. Any two faces of $T$
meet since any two 3-element subsets of a 5-element set intersect.
The three vertices of the equatorial triangle have face degree~4 and the
two other vertices have face degree~3. Thus $\xi(T)=6$ and $\Delta(T)=4$.
Together with Remark~\ref{rem:sphere} this gives
\[
 1\leq C(S^2)\leq 4,\qquad 2\leq K(S^2)\leq 5.
\]

\noindent\textit{The projective plane and the M\"obius band.}
Identifying antipodal points of the boundary of a regular icosahedron
we obtain a triangulation $T$ of the real projective plane $\mathbb{R}P^2$
with 6 vertices and 10 faces. Each vertex has the face degree~5 and any two faces of $T$ meet.
Hence
\[
 C(\mathbb{R}P^2)\geq 10-6=4,\qquad K(\mathbb{R}P^2)\geq 10-5=5.
\]
Deleting the interior of a face $\sigma$ of $T$ we obtain a triangulation of the
M\"obius band $M$. The 9 remaining faces still meet pairwise and
the 3 vertices outside $\sigma$ still have face degree~5. Therefore
$
 C(M)\geq 3$ and $ K(M)\geq 4$.
\medskip

\noindent\textit{The $2$-skeleton of a $4$-simplex.}
Let $P$ be the $2$-skeleton of a $4$-simplex with its natural
triangulation $T$. Again any two faces of $T$ meet.
There are $\binom{5}{3}=10$ faces and each vertex belongs to
$\binom{4}{2}=6$ of them. Therefore
$
 C(P)\geq 5$ and $ K(P)\geq 4.$

\begin{proposition}
For every positive integer $N$ there is a finite 
$2$-polyhedron $P$ such that $C(P)\geq N$ and $K(P)\geq N$.
\end{proposition}

\begin{proof}
For $m\geq 2$, let $P_m$ be obtained by gluing $m$ copies of a closed
disk along their common boundary circle. 
Triangulate this circle with three vertices $a,b,c$.
Take the first disk to be the triangle $abc$. In each of the other
disks join an interior vertex to $a,b,c$. The resulting triangulation
$T_m$ of $P_m$ has $m+2$ vertices and $3m-2$ faces. Every face contains at least
two of the vertices $a,b,c$ and so any two faces meet. Thus
$\xi(T_m)=3m-2$. Each of the vertices $a,b,c$ has face degree $1+2(m-1)=2m-1$
and all other vertices have face degree~3. Hence
\[
 C(P_m)\geq (3m-2)-(m+2)=2m-4,\qquad
 K(P_m)\geq (3m-2)-(2m-1)=m-1.
\]
Taking $m=N+3$ proves the claim.
\end{proof}

The polyhedron $P_m$ in this construction  is homotopy equivalent to a wedge of \(m-1\) copies of \(S^2\), as is seen by collapsing the first disk to a point. Therefore $P_m $ is simply connected for all $m\geq 2$ which shows that the invariants $C,K$ are not determined by the fundamental group.

\section{The face chromatic polynomial}

We briefly discuss the \emph{face chromatic polynomial} $P_T$ associated with a finite triangulation $T$ of a $2$-polyhedron $P$. The value of $P_T$ at any nonnegative integer $q$ is the number of pure face
colorings of $T$ from a  palette of $q$ colors. That $P_T$ is  a polynomial follows from the next    claim.

\begin{proposition}\label{prop:chrompoly} Let $G_T$ be the simple graph whose vertices are the faces of $T$ and whose edges are unordered pairs of distinct faces sharing a vertex of $T$.
Then for every nonnegative integer $q$,
 we have $
 P_T(q)=\chi_{G_T}(q)$,
where $\chi_{G_T}$ is the ordinary chromatic polynomial of the graph $G_T$.
\end{proposition}

\begin{proof}
Assigning each face's color to the corresponding vertex in $G_T$ gives a bijection
between pure face colorings of $T$ and proper vertex colorings of $G_T$
from the same palette.
\end{proof}

As a consequence, the polynomial $P_T$  is monic of degree equal to the number of faces of $T$, and
$P_T=1$ when $T$ has no faces. For a nonnegative integer $q$,
the inequality $
 P_T(q)>0$ holds if and only if $ q\ge\xi(T)$.
In particular, Theorems~\ref{thm:number} and~\ref{thm:main} give $P_T(q)>0$ for all integers
$q\geq |V(T)|+C(P)$ and for all integers $q\geq \Delta(T)+K(P)$.

We can compute the coefficients of  $q^{f-1}$ and $q^{f-2}$ in the  polynomial $P_T(q)$ where $f=|F(T)|$ is the number of faces in $T$.

\begin{proposition}\label{prop:second-coefficient}
If $f\geq 1$ then the coefficient of $q^{f-1}$ in the face chromatic polynomial $P_T(q)$ is
\[
 \sum_{e\in E(T)}\binom{\ord_T(e)}{2}  -\sum_{v\in V(T)}\binom{d(v)}{2}.
\]
\end{proposition}

\begin{proof}
We first show that the coefficient in question is equal to $-|E(G_T)|$.
By Proposition~\ref{prop:chrompoly}, $P_T(q)$ counts the proper colorings
of the $f$ vertices of $G_T$ from a palette of $q$ colors. Let $X$ be the set of all colorings of the vertices of $G_T$ from the given palette,
without any restrictions. Clearly, $|X|=q^f$. For each edge $e$ of $G_T$,
let $A_e\subseteq X$ be the set of colorings in which the two endpoints of $e$
have the same color. A coloring of the vertices of $G_T$  is proper if and only if it belongs to none
of the sets $A_e$. Hence
\[
 P_T(q)=\chi_{G_T}(q) =\left|X\setminus\bigcup_{e\in E(G_T)}A_e\right|.
\]
By the inclusion--exclusion principle,
\[
 P_T(q)=\sum_{S\subseteq E(G_T)}(-1)^{|S|}
 \left|\bigcap_{e\in S}A_e\right|,
\]
where the intersection corresponding to $S=\varnothing$ is understood to be $X$.

Let $k(S)$ be the number of connected components of the graph with
vertex set $V(G_T)$ and edge set $S$.
A coloring belongs to $\bigcap_{e\in S}A_e$ if and only if it is constant on
 each connected component of this graph. The colors on distinct components
can be chosen independently.
 Thus, the intersection has cardinality
$q^{k(S)}$, and so
\[
 P_T(q)=\sum_{S\subseteq E(G_T)}(-1)^{|S|}q^{k(S)}.
\]
The empty set contributes $q^f$ to the right-hand side, and each one-element
subset of $E(G_T)$ contributes $-q^{f-1}$. If $\vert S \vert \geq 2$,
then $k(S)\leq f-2$. Hence only one-element subsets of $ E(G_T)$ contribute to the
coefficient of $q^{f-1}$, which is therefore equal to $-|E(G_T)|$.

It remains to express $-|E(G_T)|$ in terms of $T$. At each vertex $v$
of $T$ there are $\binom{d(v)}{2}$ unordered pairs of distinct faces of $T$ 
containing $v$. The sum over all $v$ counts each pair of distinct faces once if the faces
share  one vertex, twice if they share an edge, and not at all otherwise.
For each edge $e$ of $T$, exactly   $\binom{\ord_T(e)}{2}$ unordered pairs of
faces contain $e$. The sum over all $e$ counts all pairs of faces sharing an edge. Subtracting this sum from the sum over the vertices leaves one count for
each edge of $G_T$. Taking the negative gives the number in the claim.
\end{proof}

\begin{proposition}\label{prop:third-coefficient}  Let $m=|E(G_T)|$ and let $r=r(T)$ be the number of unordered triples of distinct faces of~$T$ such that any two of these faces have a common vertex but no vertex belongs to all three faces.
If $f\geq2$, then the coefficient of $q^{f-2}$ in $P_T(q)$ is equal to
\[
 \binom m2-\sum_{v\in V(T)}\binom{d(v)}3
 +\sum_{e\in E(T)}\binom{\ord_T(e)}3-r(T).
\]
\end{proposition}

\begin{proof}
In the inclusion--exclusion formula above, the terms contributing to the coefficient of $q^{f-2}$ correspond to edge sets $S$ with $k(S)=f-2$. Since the graph $G_T$ is simple, such a set $S$ consists either of two distinct edges or of the three edges of a triangle. 
  Thus the coefficient of $q^{f-2}$ is $\binom m2$ minus the number of triangles of $G_T$.
Each triangle of $G_T$ is a triple of pairwise intersecting faces of $T$. The number of triples of faces with a common vertex is $\sum_v\binom{d(v)}3$, except that triples containing a common edge are counted here twice. Subtracting $\sum_e\binom{\ord_T(e)}3$ removes this duplication. The remaining triangles are counted by the number $r(T)$. This proves the formula.
\end{proof}

Two triangulations of the same 2-polyhedron can have different face chromatic polynomials.
For example, a disk triangulated by a single triangle has the polynomial $q$.
Joining an interior point of that triangle to its three vertices gives another triangulation of the disk with
three faces  sharing the new vertex. The face chromatic polynomial of the latter triangulation is $q(q-1)(q-2)$.

\section{List colorings}

We can extend our results by allowing  available colors to depend
on the faces, as in the theory of graph list colorings~\cite{ErdosRubinTaylor1980}. Fix an infinite set $L$, for example $L=\mathbb{N}$. For a triangulation $T$ of~$P$ and a face $\sigma$
of $T$,  a \emph{list of colors} of $\sigma$  is a finite set $L(\sigma)\subset L$. A pure face coloring of
$T$ from the lists $\{L(\sigma)\}_\sigma$ is a pure face coloring assigning to
each face $\sigma$ an element of $L(\sigma)$. The smallest non-negative
integer $q$ for which a pure face coloring exists for every family of lists
of cardinality $q$ is denoted $\xi_{\ell}(T)$. 
The inequality $\xi(T)\leq\xi_\ell(T)$ follows by giving all faces the same list. The constructions in this paper give the following result.

\begin{theorem}\label{thm:list}
Theorems~\ref{thm:number} and~\ref{thm:main} hold with $\xi$ replaced by $\xi_\ell$
 possibly with different least constants. The upper bounds of Lemmas~\ref{lem:linear}, \ref{lem:vertices}, and Theorem~\ref{thm:degree} hold with $\xi$ replaced by $\xi_\ell$.
\end{theorem}

\begin{proof} Suppose that $T$ has at least one face as otherwise $\xi(T)=\xi_\ell(T)=0$.
Suppose that each face has been given a list of $q$ colors where  $q$ is a natural number.  Suppose also that the faces can be ordered so that each face meets at most $q-1$ preceding faces. We  color the faces in this order. When we reach a face $\sigma$, the preceding faces meeting it forbid at most $q-1$ colors in the list of $\sigma$. Thus at least one color in this list remains available, and we assign one of the available colors  to $\sigma$. 

In Section~\ref{sec:vertices} the order of Lemma~\ref{lem:degrees} has this property for $q=M$. In Section~\ref{sec:maximum} the reverse order of removal has this property for $q= \Delta(T)+2t-2$. This proves the theorem.
\end{proof}

If $C_\ell(P)$ and $K_\ell(P)$ denote the least nonnegative integers in the two list versions, then
\[
 C(P)\leq C_\ell(P),\qquad K(P)\leq K_\ell(P).
\]

\bigskip
\noindent
Department of Mathematics\\
Indiana University\\
Bloomington, Indiana 47405, USA

\end{document}